\documentclass[reqno]{amsart}

\usepackage[english]{babel}

\usepackage{amssymb,latexsym}
\usepackage{mathtools,amscd}
\usepackage{booktabs}

\usepackage{xcolor}
\usepackage{aliascnt}
\usepackage[colorlinks=true,allcolors=red!45!black]{hyperref}
\usepackage[nameinlink,noabbrev]{cleveref}

\numberwithin{equation}{section}

\DeclareMathAlphabet{\curly}{OT1}{rsfs}{n}{it}
 
\DeclareMathOperator{\Aut}{Aut}

\DeclareMathOperator{\Pic}{Pic}
\DeclareMathOperator{\rank}{rank}

\DeclareMathOperator{\im}{Im}

\DeclareMathOperator{\Tors}{Tors}

\DeclareMathOperator{\id}{Id}

\DeclareMathOperator{\Mon}{Mon}

\DeclareMathOperator{\rk}{\operatorname{rank}}

\def\C{\mathbb{C}}
\def\P{\mathbb{P}}
\def\Q{\mathbb{Q}}
\def\Z{\mathbb{Z}}
  
\def\R{\mathbb{R}}

\def\F{\mathbb{F}}

\newcommand{\frakf}{\ensuremath{\mathfrak{f}}}
\newcommand{\frakt}{\ensuremath{\mathfrak{t}}}
\newcommand{\fraki}{\ensuremath{\mathfrak{i}}}

\newcommand{\DeclareSharedTheorem}[4]{%
  \newaliascnt{#1}{#2}%
  \newtheorem{#1}[#1]{#3}%
  \aliascntresetthe{#1}%
  \crefname{#1}{#3}{#4}%
}

\theoremstyle{plain}
\newtheorem{main}{Theorem}

\crefname{main}{Theorem}{Theorems}
\newtheorem{thm}{Theorem}[section]
\crefname{thm}{Theorem}{Theorems}
\DeclareSharedTheorem{prop}{thm}{Proposition}{Propositions}
\DeclareSharedTheorem{lemma}{thm}{Lemma}{Lemmas}
\DeclareSharedTheorem{conj}{thm}{Conjecture}{Conjectures}
\DeclareSharedTheorem{problem}{thm}{Problem}{Problems}
\DeclareSharedTheorem{cor}{thm}{Corollary}{Corollaries}
\DeclareSharedTheorem{coro}{main}{Corollary}{Corollaries}
\DeclareSharedTheorem{lem}{thm}{Lemma}{Lemmas}
\DeclareSharedTheorem{sublem}{thm}{Sublemma}{Sublemmas}
\DeclareSharedTheorem{nota}{thm}{Notations}{Notations}
\DeclareSharedTheorem{obs}{thm}{Observation}{Observations}
\DeclareSharedTheorem{examples}{thm}{Example}{Examples}
\DeclareSharedTheorem{question}{thm}{Question}{Questions}

\crefname{claim}{Claim}{Claims}

\theoremstyle{definition}
\DeclareSharedTheorem{defn}{thm}{Definition}{Definitions}
\DeclareSharedTheorem{rmk}{thm}{Remark}{Remarks}
\theoremstyle{plain}

\title{Involutions of generalized Kummer-type manifolds}

\author[R\u asdeaconu]{Rare\c s R\u asdeaconu}

\address{        
        Department of Mathematics, 1326 Stevenson Center, Vanderbilt University, Nashville, TN 37240, USA}
  \address{
	Institute of Mathematics of the Romanian Academy,  P.O. Box 1-764, Bucharest 014700,  Romania}



\email{rares.rasdeaconu@vanderbilt.edu}

\begin{document}

\begin{abstract}
We prove that no real structure or nontrivial holomorphic involution on a manifold 
of generalized Kummer \(n\)-type is Smith--Thom maximal, provided \(n\geq2\). 
For natural involutions on \(K_n(A)\), we give explicit lower bounds for the 
Smith--Thom deficiency, the difference between the total mod-\(2\) Betti numbers 
of \(K_n(A)\) and the fixed locus of the involution.
\end{abstract}

\maketitle

\tableofcontents


\section{Introduction and main results}
\label{sec:introduction}


Lagrangian submanifolds of compact hyper-K\"ahler manifolds are of
interest from both geometric and topological points of view.
Here we would like to understand what restrictions, if any, the
topology of the ambient manifold imposes on that of its Lagrangian
submanifolds. An example of such a restriction would be an upper
bound for their total Betti number depending only on the topology
of the ambient manifold. Even in complex dimension two, however, no such bound exists.
Indeed, every nonsingular curve on a projective 
\(K3\) surface \(S\) is Lagrangian with respect to the holomorphic symplectic form on \(S\). 
If \(H\) is a very ample divisor on \(S\), by considering general members of \(|mH|\) for 
\(m\geq 1,\) one finds connected Lagrangian submanifolds of arbitrarily large genus.
Nevertheless, the situation is quite different for a remarkable class of Lagrangian 
submanifolds. 

On a hyper-K\"ahler manifold, the nonempty fixed loci of holomorphic antisymplectic 
involutions are complex Lagrangian submanifolds, while those of antiholomorphic 
involutions are real Lagrangian submanifolds with respect to a suitable K\"ahler form. 
In such cases, Smith theory bounds 
the total mod-\(2\) Betti number of the fixed locus by that of the ambient 
manifold.
More precisely,
if \(c\) is a smooth involution on a compact manifold \(Y\) with fixed
locus \(Y^c\), the Smith--Thom inequality gives
\begin{equation}
\label{eq: STineq}
 b_*(Y^c;\F_2)\leq b_*(Y;\F_2),
 \end{equation}
where \( b_*(Z;\F_2)=\sum_i\dim_{\F_2}H^i(Z;\F_2).\)
We call \(c\) \emph{Smith--Thom maximal} if equality holds in the
Smith--Thom inequality and define its \emph{Smith--Thom deficiency} by
\begin{equation}
\label{eq: STdef}
 \mathfrak D(c)=b_*(Y;\F_2)-b_*(Y^c;\F_2).
\end{equation}

Returning to the example above, we see that a nonsingular curve \(C\) on
a \(K3\) surface \(S\) which occurs as a connected component of the fixed
locus of an involution must satisfy \(2+2g(C)\leq b_*(S;\F_2)=24\).
Moreover, the Smith--Thom inequality is sharp for involutions on
\(K3\) surfaces. For instance, the fixed locus of complex conjugation
on a nonsingular real quartic surface in \(\P^3\) can be the disjoint
union of a sphere and an orientable surface of genus ten
\cite[\S3.5.4(1)]{DK}. The total mod-\(2\) Betti number of the fixed
locus is then \(2+22=24\), so such a surface is Smith--Thom maximal.

In passing from \(K3\) surfaces to compact hyper-K\"ahler manifolds
of complex dimension at least four, one would like to know whether
the Smith--Thom bound can still be attained by Lagrangian
submanifolds arising as fixed loci of antiholomorphic or
holomorphic antisymplectic involutions.  Once formulated in terms of fixed loci,
the problem can also be considered for holomorphic symplectic
involutions, whose fixed loci consist of holomorphic symplectic
submanifolds. Following \cite{HKFJM2019,BFGK}, we use the term
\emph{brane involution} to refer collectively to real structures
and nontrivial holomorphic symplectic or antisymplectic involutions.

\smallskip

A compact hyper-K\"ahler manifold, in the sense used here, is a simply
connected compact K\"ahler manifold whose space of holomorphic two-forms
is spanned by an everywhere nondegenerate form. In complex dimension
two, these are precisely the \(K3\) surfaces. The known deformation types
in higher dimensions are represented by Hilbert schemes of points on
\(K3\) surfaces, generalized Kummer manifolds, and O'Grady's examples
in complex dimensions six and ten \cite{Beauville,HKOGrady1999,HKOGrady2003}.

One can start by looking at the Hilbert square of a \(K3\) surface.
The fixed loci described by Beauville in his study of
holomorphic antisymplectic involutions on deformations of the Hilbert
square \cite{BeauvilleAntisymplectic} do not attain the Smith--Thom bound.
For real structures induced from the surface itself, a more general
result is known. Kharlamov and R\u asdeaconu showed in
\cite[Corollary~1.3]{KR2025} that the Hilbert square of a real
projective \(K3\) surface, equipped with the induced real structure,
is Smith--Thom non-maximal, even when the surface itself is maximal.
This result led Lie Fu to ask whether there exist compact
hyper-K\"ahler manifolds of complex dimension at least four
admitting maximal real structures \cite[\S1.4]{Fu25}.

For manifolds of \(K3^{[n]}\)-type, \(n\geq2\), Billi, Fu, Grossi,
and Kharlamov answered Fu's question and, in fact, proved that none
of these manifolds admits a maximal brane involution \cite{BFGK}.
They asked whether the same conclusion holds for the remaining
known deformation types \cite[Question~8.4]{BFGK}. In the case of
holomorphic symplectic involutions, they also raised the problem
of improving the upper bound on the total mod-\(2\) Betti number
of the fixed locus given by the Smith--Thom inequality
\cite[Question~8.7]{BFGK}.

\smallskip

In the present paper we address these questions for manifolds of generalized
Kummer type. For an abelian surface \(A\), the generalized Kummer manifold
\(K_n(A)\) is the fiber over the origin of the summation map
\(A^{[n+1]}\rightarrow A,\)
where \(A^{[n+1]}\) denotes the Hilbert scheme of length-\((n+1)\)
subschemes of \(A\). It is a hyper-K\"ahler manifold of complex
dimension \(2n\) \cite{Beauville}, and manifolds of generalized Kummer \(n\)-type
are those deformation equivalent to \(K_n(A)\). Our first result
concerns the two classes of involutions whose nonempty fixed loci are
Lagrangian submanifolds.

\begin{main}
\label{thm:main}
No manifold of generalized Kummer \(n\)-type with \(n\geq2\)
admits a Smith--Thom maximal real structure or holomorphic
antisymplectic involution.
\end{main}

Holomorphic symplectic involutions require a separate treatment.
We obtain:

\begin{main}
\label{thm:symplectic}
No manifold of generalized Kummer \(n\)-type with \(n\geq2\)
admits a nontrivial holomorphic symplectic involution that is
Smith--Thom maximal.
\end{main}

Together, \Cref{thm:main,thm:symplectic} give a negative answer
to the question of Billi, Fu, Grossi, and Kharlamov
\cite[Question~8.4]{BFGK} for manifolds of generalized Kummer
\(n\)-type, \(n\geq2\).

\begin{coro}
\label{coro::main}
No manifold of generalized Kummer \(n\)-type with \(n\geq2\)
admits a Smith--Thom maximal brane involution.
\end{coro}

Once maximality is excluded, it is natural to ask how far the total mod-\(2\) Betti number of the 
fixed locus falls short of that of the ambient manifold. We obtain effective lower bounds for the 
Smith--Thom deficiency of natural involutions on generalized Kummer manifolds \(K_n(A)\), 
namely, those induced by holomorphic or antiholomorphic involutions of the underlying abelian 
surface \(A\). Our bounds thus address \cite[Question~8.7]{BFGK} in the case of natural 
holomorphic symplectic involutions, but also apply to natural real structures and holomorphic 
antisymplectic involutions.

\begin{main}
\label{thm:intro-deficiency}
Let \(A\) be an abelian surface and let \(N=n+1\geq3\).
Write \(N=2^a d\) with \(d\) odd. The following table gives lower bounds for the
Smith--Thom deficiency of natural involutions on \(K_n(A)\).

\medskip

\begin{center}
\begingroup
\normalfont
\small
\setlength{\tabcolsep}{7pt}
\renewcommand{\arraystretch}{1.4}

\begin{tabular}{@{}lccc@{}}
\toprule
& \multicolumn{3}{c}{Lower bound for \(\mathfrak D(c)\)}\\
\cmidrule(lr){2-4}
Involution
  & \(N\) odd
  & \(N=4\)
  & \(N\geq6\) even\\
\midrule
\shortstack[l]{Antiholomorphic or\\
holomorphic antisymplectic}
  & \(N^4-N^2\)
  & \(30\)
  & \(\max\{N^4(1-d^{-2}),\,N^3(N-2a)\}\)\\
\addlinespace[5pt]
Inversion-type
  & \(N^4-1\)
  & \(30\)
  & \(\max\{N^4(1-d^{-4}),\,N^3(N-2a)\}\)\\
\addlinespace[5pt]
\shortstack[l]{Nonzero two-torsion\\translation}
  & ---
  & \(60\)
  & \(4(N^2-1)\)\\
\bottomrule
\end{tabular}

\endgroup
\end{center}

\smallskip

Here an inversion-type involution is the composition of inversion with translation 
by an element of \(A[N]\). The dash indicates that the corresponding involution
does not occur.
\end{main}


\subsection{The main ideas of the proofs}


A necessary condition for Smith--Thom maximality is that the underlying
involution act trivially on cohomology with \(\F_2\)-coefficients.
We show that a brane involution cannot act trivially modulo two on
the torsion-free parts of both second and middle cohomology.
We first establish the obstruction on natural generalized Kummer
models and then pass to arbitrary manifolds of the same deformation type.

Let \(X=K_n(A)\) and \(N=n+1\). The classes of the punctual Hilbert
schemes supported at the \(N\)-torsion points of \(A\) span a copy
of the regular representation of the translation group \(A[N]\)
in \(M=H^{2n}(X,\Z)/\Tors\). In \Cref{prop:translation-mod-two-faithfulness}, 
we prove that the translation action remains faithful after reduction
modulo two. Using this fact, we prove in \Cref{thm:gK} that every natural
brane involution acts nontrivially on \(M/2M\).

To pass from natural involutions to involutions on arbitrary manifolds
of generalized Kummer type, we use monodromy.
In \Cref{thm:kummer-type-nonmaximality}, we prove that if
a real structure or a holomorphic antisymplectic involution
acts trivially modulo two on second cohomology, then its
action on integral cohomology is conjugate to that of
a natural involution.
For holomorphic symplectic involutions, we show that triviality of
the action on second cohomology modulo two implies triviality on
integral second cohomology. In this case, the manifold together with
its involution can be deformed to a natural generalized Kummer model.

The quantitative results in \Cref{thm:intro-deficiency} build on
these obstructions. For a brane involution \(c\), twice the rank
of \(c^*-\id\) on cohomology with \(\F_2\)-coefficients is a lower
bound for the Smith--Thom deficiency. Using again the translation
representation in middle cohomology, we obtain explicit estimates
for this rank.

Our general strategy is similar to that of Billi, Fu, Grossi, and Kharlamov in 
their study of maximality for manifolds of \(K3^{[n]}\)-type \cite{BFGK}.  
In the generalized Kummer case, our approach owes much to the work 
of Hassett and Tschinkel \cite{HT} on generalized Kummer fourfolds, 
particularly to their study of the translation action on middle cohomology, 
their construction of Lagrangian planes, and their results on the deformation 
of automorphisms. The use of punctual classes to distinguish certain 
symplectic involutions on generalized Kummer sixfolds was noted 
by Kamenova, Mongardi, and Oblomkov \cite[Remark~1]{KMOErratum}. 
These classes also appear in the recent work of Floccari and Fu on the 
Hodge conjecture \cite[\S8.1--8.2]{FloccariFu2026}.


\subsection*{Acknowledgements}


This work was initiated during the author's visit to the University
of Strasbourg in 2025. The author is grateful to Vanderbilt
University, in particular to Dan Margalit, for supporting this visit,
and to Lie Fu for his hospitality and support in Strasbourg.
The author also thanks V. Kharlamov for many valuable discussions
and encouragement throughout the preparation of this work.


\subsection*{AI Statement}


The main ideas and initial proofs were developed by the author without AI assistance. 
In developing this work, the author benefited from discussions with ChatGPT, which 
helped explore alternative approaches and develop some of the mathematical arguments.
Some of the author's arguments were simplified, while others were completed through 
this process. The manuscript was written by the author, who also used ChatGPT 
for grammar checking and for suggestions on improving the presentation. The author 
takes full responsibility for the mathematical content of the paper.


\section{Preliminaries}
\label{sec:hyperkahler-preliminaries}


\subsection{Hyper-K\"ahler manifolds and brane involutions}
\label{subsec:brane-involutions}


We recall the basic definitions and constructions used throughout the
paper. Standard references are
\cite{Beauville,Huybrechts,MarkmanSurvey}.

\begin{defn}
A compact simply connected K\"ahler manifold \(X\) is \emph{hyper-K\"ahler} if it admits an 
everywhere nondegenerate holomorphic two-form \(\sigma\) such that 
\(H^0(X,\Omega_X^2)=\C\sigma\).
\end{defn}

The nondegeneracy of \(\sigma\) implies that \(X\) has even complex dimension. Furthermore,
any compact hyper-K\"ahler manifold \(X\) with \(\dim_{\C}X=2n\) carries an integral, symmetric,
primitive, nondegenerate bilinear pairing
\[
 q_X:H^2(X,\Z)\times H^2(X,\Z)\longrightarrow\Z,
\]
of signature \((3,b_2(X)-3),\) known as the Beauville--Bogomolov--Fujiki (BBF) pairing 
\cite{Beauville}. This form is characterized, up to the standard normalization, by the Fujiki 
relation \cite{MarkmanSurvey}
\[
 \int_X\alpha^{2n}=c_Xq_X(\alpha,\alpha)^n,
\]
for a positive rational constant \(c_X\).

Small deformations of a compact hyper-K\"ahler manifold remain hyper-K\"ahler 
\cite[Proposition~9]{Beauville}. Two such manifolds are said to have the same 
\emph{deformation type} if they belong to the same connected deformation class.

\smallskip

Let \(X\) be a compact hyper-K\"ahler manifold, with complex structure \(I\) and holomorphic 
symplectic form \(\sigma\). By Yau's theorem, every K\"ahler class \(\omega\in H^2(X,\R)\) 
determines a unique Ricci-flat K\"ahler metric \(g\) whose associated K\"ahler form \(\omega_I\) 
satisfies \([\omega_I]=\omega\). After a suitable normalization of \(\sigma\), the pair \((g,I)\) 
extends to a hyper-K\"ahler structure \((g,I,J,K)\), where \(I,J,K\) are \(g\)-orthogonal complex 
structures satisfying the quaternionic relations \(I^2=J^2=K^2=-\id,\, IJ=K=-JI\). Let \(\omega_J\) 
and \(\omega_K\) denote the K\"ahler forms associated with \(g\) and the complex structures \(J\) 
and \(K\), respectively. Then \(\sigma=\omega_J+i\omega_K.\)

\begin{defn}
A \emph{brane involution} is a nontrivial real-analytic involution \(c:X\to X\) for which there 
exists a compatible hyper-K\"ahler metric \(g\) such that \(c\) is an isometry and
\(c^*\omega_I=\pm\omega_I\).
\end{defn}

Since \(c\) is an isometry, the latter condition is equivalent to \(dc\circ I=\pm I\circ dc.\)
Therefore, \(c\) is either holomorphic or antiholomorphic with respect to \(I\). Conversely, 
given a nontrivial holomorphic or antiholomorphic involution and a K\"ahler class \(\alpha\), 
choose \(\alpha+c^*\alpha\) in the holomorphic case and \(\alpha-c^*\alpha\) in the 
antiholomorphic case. Both are K\"ahler classes. Uniqueness of the Ricci-flat representative 
makes \(c\) an isometry of the corresponding metric. We use this choice of metric whenever 
we discuss a brane involution.

\smallskip

The possible actions of a brane involution \(c\) on the holomorphic symplectic form 
are classified as follows.

If \(c\) is holomorphic, then \(c^*\sigma=\lambda\sigma\) for some \(\lambda\in\C^*\), 
since \(H^0(X,\Omega_X^2)=\C\sigma\). As \(c^2=\id\), we have \(\lambda^2=1\), and 
hence
\[
 c^*\sigma=\pm\sigma.
\]
We call \(c\) \emph{symplectic} if \(c^*\sigma=\sigma\) and \emph{antisymplectic} if 
\(c^*\sigma=-\sigma\).

If \(c\) is antiholomorphic, then \(c^*\sigma=\lambda\overline{\sigma}\) for some 
\(\lambda\in\C^*\). Since \(c^2=\id\), we have \(|\lambda|=1\). Multiplying \(\sigma\) 
by a suitable constant of modulus one, we may assume that
\[
 c^*\sigma=\overline{\sigma}.
\]
An antiholomorphic involution on a complex manifold is called a \emph{real structure}.


\subsection{Affine involutions of complex tori}
\label{sec:setting}


We recall some classical facts about holomorphic and antiholomorphic involutions of 
complex tori, referring to \cite[Chapter~1, \S1]{BLTori} and \cite[\S3.7.1]{DK}.

\smallskip

Let \(A=V/\Lambda\) be an abelian surface, where
\(V\simeq\C^2\) and \(\Lambda\) is a lattice of rank four.
Every holomorphic or antiholomorphic automorphism \(\varphi\)
of \(A\) can be written uniquely as
\[
 \varphi=t_b\circ s,
\]
where \(t_b\) is translation by \(b=\varphi(0)\) and \(s\)
is a group automorphism of \(A\) of the same holomorphic or
antiholomorphic type as \(\varphi\).
The map \(s\) is induced by a real-linear automorphism
\(S:V_{\R}\longrightarrow V_{\R}\) satisfying
\[
 S(\Lambda)=\Lambda,\qquad
 SJ=
 \begin{cases}
  JS,&\text{if \(\varphi\) is holomorphic},\\
  -JS,&\text{if \(\varphi\) is antiholomorphic},
 \end{cases}
\]
where \(J\) is the complex structure on \(V_{\R}\).
Since
\[
 (t_b\circ s)^2=t_{b+s(b)}\circ s^2,
\]
the condition \(\varphi^2=\id\) is equivalent to \(s^2=\id\) and \(s(b)=-b\).

\begin{lemma}
\label{lem:eigenspaces}
Let \(S\) be the linear part of a holomorphic or antiholomorphic
involution of \(A\), and let
\[
 V^\pm=\ker(S\mp\id),
 \qquad
 \Lambda^\pm=\Lambda\cap V^\pm.
\]
Then \(\Lambda^\pm\) are saturated sublattices of \(\Lambda\)
of rank \(\dim_{\R}V^\pm\), and
\[
 2\Lambda\subseteq\Lambda^+\oplus\Lambda^-\subseteq\Lambda.
\]
If the involution is antiholomorphic, or holomorphic with
\(S\neq\pm\id\), then
\[
 \rk\Lambda^+=\rk\Lambda^-=2.
\]
\end{lemma}

\begin{proof}
Since \(S\) preserves \(\Lambda\), its eigenspaces are defined
over \(\Q\), and hence
\(\rk\Lambda^\pm=\dim_{\R}V^\pm\).
The eigensublattices are saturated, being kernels of
endomorphisms of the free abelian group \(\Lambda\).
Furthermore, for every \(x\in\Lambda\), we have
\[
 2x=(x+Sx)+(x-Sx)\in\Lambda^+\oplus\Lambda^-.
\]

In the antiholomorphic case, the relation \(SJ=-JS\)
implies that \(J\) interchanges \(V^+\) and \(V^-\), so
both have real dimension two.
In the holomorphic case, \(J\) preserves both eigenspaces,
which are therefore complex subspaces of \(V\).
If \(S\neq\pm\id\), each has complex dimension one.
\end{proof}


\section{Generalized Kummer manifolds and their natural involutions}


\subsection{Generalized Kummer manifolds}


Let \(A\) be an abelian surface, \(N=n+1\), and consider the
Hilbert--Chow morphism
\(
 \pi_N:A^{[N]}\to A^{(N)}.
\)
The group law on \(A\) induces the addition morphism
\[
 \alpha_N:A^{(N)}\longrightarrow A,
 \qquad
 \sum_i m_i[x_i]\longmapsto\sum_i m_i x_i.
\]
Let \(\Sigma_N=\alpha_N\circ\pi_N:A^{[N]}\longrightarrow A\).

\begin{defn}
The \emph{generalized Kummer manifold} associated with \(A\) is
\(K_n(A)=\Sigma_N^{-1}(0)\).
\end{defn}

Beauville proved \cite{Beauville} that \(K_n(A)\) is a hyper-K\"ahler
manifold of complex dimension \(2n\).

\smallskip

For \(n\geq2\), let \(\Delta_n(A)\subset K_n(A)\) be the restriction
of the exceptional divisor of the Hilbert--Chow morphism, and let
\(2\delta_0=[\Delta_n(A)]\).
There is an orthogonal decomposition \cite[\S4.3.1]{Yoshioka} of
integral Hodge structures
\[
 H^2(K_n(A),\Z)
 =
 H^2(A,\Z)\oplus\Z\delta_0,
\]
where the BBF pairing restricts to the ordinary intersection form on
\(H^2(A,\Z)\) and
\[
 q_{K_n(A)}(\delta_0,\delta_0)=-2(n+1).
\]
Therefore
\begin{equation}
\label{eq:BBF-lattice-kummer}
 \bigl(H^2(K_n(A),\Z),q_{K_n(A)}\bigr)
 \simeq U^{\oplus3}\oplus\langle-2(n+1)\rangle.
\end{equation}
Here \(U\) is the hyperbolic plane with Gram matrix
\(
 \displaystyle\left(\begin{array}{cc}0&1\\1&0\end{array}\right).
\)

\begin{defn}
A compact hyper-K\"ahler manifold \(Y\) is said to be of
\emph{generalized Kummer \(n\)-type}, or simply of
\emph{Kummer \(n\)-type}, if it is deformation equivalent to
\(K_n(A)\) for an abelian surface \(A\).
\end{defn}

We refer to \(K_n(A)\) itself as a \emph{natural generalized Kummer model},
and we will assume \(n\geq2\), unless otherwise stated.


\subsection{Natural automorphisms and involutions}
\label{subsec:induced}


Natural automorphisms of generalized Kummer manifolds were studied by 
Boissi\`ere, Nieper-Wi{\ss}kirchen, and Sarti \cite[\S3.1]{BNS11}. Natural brane involutions induced by 
involutions of the abelian surface preserving the origin also appear in 
\cite[Corollary~3.6]{HKFJM2019}. In the case of the classical Kummer surfaces, Krasnov 
also considered real structures induced by antiholomorphic involutions of the underlying 
torus with nonzero translation parts \cite[Proposition~1.7]{Krasnov2019}. We consider here 
both holomorphic and antiholomorphic involutions without requiring them to preserve the 
origin. 

\smallskip

Let \(\varphi=t_b\circ s\) be a holomorphic or antiholomorphic automorphism of an abelian surface \(A\), with \(s\) preserving
the origin. It induces automorphisms \(\varphi^{[N]}\) and
\(\varphi^{(N)}\) of the Hilbert scheme \(A^{[N]}\) and the
symmetric product \(A^{(N)}\), respectively, of the same
holomorphic or antiholomorphic type.

\begin{lemma}
\label{lem:natural-conjugation}
For every \(\xi\in A^{[N]}\), we have
\begin{equation}
\label{eq:affine-nat-sum}
 \Sigma_N\bigl(\varphi^{[N]}(\xi)\bigr)
 =
 s(\Sigma_N\xi)+Nb.
\end{equation}
In particular, \(\varphi^{[N]}\) preserves \(K_n(A)\) if and
only if \(b\in A[N]\).
\end{lemma}

\begin{proof}
Write \(\pi_N(\xi)=\sum_i m_i[x_i]\), where \(\sum_i m_i=N\).
By the naturality of the Hilbert--Chow morphism,
\[
 \Sigma_N\bigl(\varphi^{[N]}(\xi)\bigr)
 =
 \sum_i m_i\varphi(x_i)
 =
 \sum_i m_i\bigl(s(x_i)+b\bigr)
 =
 s(\Sigma_N\xi)+Nb.
\]
The criterion for preservation of \(K_n(A)\) follows immediately.
\end{proof}

\begin{defn}
For a holomorphic or antiholomorphic automorphism
\(\varphi=t_b\circ s\) of \(A\) with \(b\in A[N]\), we call the
restriction
\[
 \frakf=\varphi^{[N]}|_{K_n(A)}
\]
the \emph{induced automorphism} on \(K_n(A)\).
If \(\varphi\) is an involution, we refer to \(\frakf\) as an
\emph{induced} or \emph{natural involution}.
\end{defn}

For \(u\in A[N]\), denote by \(\frakt_u=t_u^{[N]}|_{K_n(A)}\) the induced translation. Since 
\(\varphi\,t_u\,\varphi^{-1}=t_{s(u)}\), we have
\begin{equation}
\label{eq:affine-nat-conjugation}
 \frakf\frakt_u\frakf^{-1} = \frakt_{s(u)}.
\end{equation}

\smallskip

The linear part of the inducing involution determines
the type of the natural brane involution.

\begin{prop}
\label{prop:natural-involution-types}
Let \(\frakf\) be a natural brane involution on \(K_n(A)\) induced by an involution 
\(\varphi=t_b\circ s\) of \(A\), with \(b\in A[N]\). Then: 
\begin{enumerate}
 \item If \(\varphi\) is antiholomorphic, then \(\frakf\)
 is a real structure.

 \item If \(\varphi\) is holomorphic and \(s\neq\pm\id_A\),
 then \(\frakf\) is holomorphic antisymplectic.

 \item If \(s=-\id_A\), then \(\frakf\) is holomorphic
 symplectic. We call such an involution an
 \emph{inversion-type involution}.

 \item If \(s=\id_A\), then \(\frakf\) is a holomorphic
 symplectic involution induced by translation by a nonzero
 two-torsion point of \(A[N]\). Such involutions occur
 only when \(N\) is even.
\end{enumerate}
\end{prop}

\begin{proof}
If \(\varphi\) is antiholomorphic, so is the induced involution
\(\frakf\), proving the first assertion.

Suppose that \(\varphi\) is holomorphic, and let
\(\omega_A\) be a nonzero holomorphic two-form on \(A\).
The holomorphic symplectic form \(\omega_X\) on \(X=K_n(A)\)
is induced by \(\omega_A\) through the Hilbert-scheme construction.
Since translations act trivially on holomorphic forms, we have
\[
 s^*\omega_A=(\det\nolimits_{\C} S)\omega_A,
 \qquad
 \frakf^*\omega_X=(\det\nolimits_{\C} S)\omega_X.
\]
As \(S^2=\id\) and \(\dim_{\C}A=2\), the complex determinant of \(S\) is
\(-1\) if \(s\neq\pm\id_A\), and \(1\) otherwise.

If \(s=-\id_A\), the condition \(s(b)=-b\) is satisfied
for every \(b\in A[N]\).
If \(s=\id_A\), this condition becomes \(2b=0\).
Since \(\varphi\) is nontrivial, \(b\neq0\), and such a
point belongs to \(A[N]\) precisely when \(N\) is even.
\end{proof}


\section{Middle cohomology and the non-maximality of induced involutions}


Throughout this section, let \(X=K_n(A)\), with \(N=n+1\geq3\), and
\[
 M=H^{2n}(X,\Z)/\Tors.
\]


\subsection{The translation representation and punctual classes}
\label{subsec:translation-mid-coh}


Recall that for any positive integer \(k\),
\[
 A[k]\simeq\Lambda/k\Lambda\simeq(\Z/k\Z)^4.
\]
The translations \(\frakt_u\), \(u\in A[N]\), induce a representation of \(A[N]\) on \(M\),
\begin{equation}
\label{eq:translation-representation}
 \rho:A[N]\longrightarrow\Aut(M),
 \qquad
 \rho(u):=(\frakt_u^{-1})^*=(\frakt_{-u})^*.
\end{equation}
We equip \(M\) with its intersection pairing
\[
 (\alpha,\beta)_M=\langle\alpha\smile\beta,[X]\rangle,
\]
which is unimodular by Poincar\'e duality. Since the translations preserve the orientation 
of \(X\), the representation \(\rho\) preserves this pairing.

Let \(\varphi=t_b\circ s\) be a holomorphic or antiholomorphic involution of \(A\) with \(b\in A[N]\), 
and denote by \(\frakf_M^*\) the automorphism induced by \(\frakf^*\) on \(M\). The conjugation 
relation \eqref{eq:affine-nat-conjugation} yields
\begin{equation}
\label{eq:cohomological-conjugation}
 \frakf_M^*\rho(u){\frakf_M^*}^{-1}=\rho(s(u)).
\end{equation}

\smallskip

For \(v\in A[N]\), let \(P_v\) be the reduced punctual Hilbert scheme of length \(N\) 
supported at \(v\). It is irreducible of dimension \(N-1=n\) by Brian\c con's theorem 
\cite{Briancon}. Since \(Nv=0\), we have \(P_v\subset X\). We denote by \(p_v\in M\) 
its integral Poincar\'e dual modulo torsion.

\begin{lemma}
\label{lem:punctual}
The punctual classes satisfy
\begin{equation}
\label{eq:affine-nat-punctual}
(p_v,p_w)=(-1)^nN\,\delta_{v,w}, \qquad \rho(u)p_v=p_{v+u}.
\end{equation}
\end{lemma}

\begin{proof}
Consider the map
\[
 F:A\times X\longrightarrow A^{[N]},
 \qquad
 F(a,\xi)=t_a^{[N]}\xi.
\]
As observed by Beauville \cite[p.~769]{Beauville}, the Cartesian square
\[
\begin{CD}
 A\times X @>{F}>> A^{[N]}\\
 @V{\operatorname{pr}_1}VV @VV{\Sigma_N}V\\
 A @>{[N]}>> A
\end{CD}
\]
exhibits \(F\) as the base change of the multiplication map \([N]:A\to A\). Hence \(F\) is a 
finite \'etale cover.

Let \(\mathcal P_N\subset A^{[N]}\) be the reduced closed locus of length-\(N\)
 subschemes supported at a single point. Since \(F\) is \'etale, we have
\[
 F^*[\mathcal P_N]=\sum_{w\in A[N]}[A\times P_w].
\]
Moreover,
\[
 F_*[\{0\}\times P_v]=[P_v].
\]
By the projection formula,
\[
\begin{aligned}
 \deg_{A^{[N]}}\bigl([P_v]\cdot[\mathcal P_N]\bigr)
 &=\deg_{A\times X} \bigl([\{0\}\times P_v]\cdot F^*[\mathcal P_N]\bigr)\\
 &= \sum_{w\in A[N]} \deg_X\bigl([P_v]\cdot[P_w]\bigr)\\
 &=(p_v,p_v),
\end{aligned}
\]
where the last equality follows from the fact that distinct punctual fibers are disjoint. 
The punctual intersection formula of Ellingsrud--Str{\o}mme \cite{ES} thus gives
\[
 (p_v,p_v)=(-1)^{N-1}N=(-1)^nN.
\]

For \(v\neq w\), we have \((p_v,p_w)=0\). Finally, translation by \(u\in A[N]\) sends 
\(P_v\) onto \(P_{v+u}\). By the naturality of Poincar\'e duality,
\[
 \rho(u)p_v=p_{v+u}.
\]
\end{proof}

\begin{prop}
\label{thm:natural-kummer-middle-faithfulness}
The classes \(\{p_v:v\in A[N]\}\) span a copy of the integral regular representation 
\(\Z[A[N]]\) in \(M\). In particular, the translation representation 
\eqref{eq:translation-representation} is faithful.
\end{prop}

\begin{proof}
By \Cref{lem:punctual}, the classes \(\{p_v:v\in A[N]\}\) are pairwise orthogonal 
and have nonzero self-intersection. Hence they are linearly independent over \(\Z\). 
Since \(\rho(u)p_v=p_{v+u}\), their span is a copy of the integral regular representation 
of \(A[N].\)
\end{proof}


\subsection{The translation action modulo two}
\label{subsec:translation-mod-two-faithfulness}


The linear independence of the punctual classes over \(\Z\) does not imply their 
linear independence after reduction modulo two. For our purposes, however, 
it suffices to show that their reductions remain pairwise distinct. On a product of 
elliptic curves, this can be achieved by intersecting the punctual classes with suitable
Lagrangian projective spaces. 

\smallskip

Let \(E\) be an elliptic curve, \(B=E[N]\), and denote
\[
 X_0=K_n(E\times E),\qquad M_{X_0}=H^{2n}(X_0,\Z)/\Tors,
\]
\[
 V_0=M_{X_0}/2M_{X_0},\qquad
 P=\langle\bar p_{(s,t)}:s,t\in B\rangle_{\F_2}\subset V_0,
\]
where the bar denotes reduction modulo two.
We extend the construction of Hassett and Tschinkel
\cite[\S7]{HT} from \(N=3\) to arbitrary \(N\), using the
linear systems on both elliptic factors.

\begin{lemma}\label{lem:joint-punctual-quotient}
Let \(\varepsilon:\F_2^B\to\F_2\) be the sum of the coordinates
and let \(e_s\) be the standard basis vector indexed by \(s\in B\).
There is a \(B\times B\)-equivariant surjection
\[
 \pi:P\longrightarrow
 U:=\{(a,b)\in\F_2^B\oplus\F_2^B:
              \varepsilon(a)=\varepsilon(b)\},
 \qquad
 \pi(\bar p_{(s,t)})=(e_s,e_t),
\]
where each copy of \(B\) acts by translation on the indices of
the corresponding summand. In particular, \(\dim_{\F_2}U=2N^2-1\).
\end{lemma}

\begin{proof}
For \(x,y\in B\), consider the complete linear systems
\[
 L_x=|N[(x,0)]|\quad\text{on }\{x\}\times E,\qquad
 R_y=|N[(0,y)]|\quad\text{on }E\times\{y\}.
\]
By Abel's theorem, and since \(Nx=Ny=0\), these linear systems
give copies of \(\P^{N-1}\) in \(X_0\).
They are Lagrangian, since on the open set of divisors with
distinct points the symplectic form restricts to zero.
We claim that
\begin{equation}\label{eq:two-factor-pairing}
 \langle p_{(s,t)},[L_x]\rangle=\delta_{s,x},
 \qquad
 \langle p_{(s,t)},[R_y]\rangle=\delta_{t,y}.
\end{equation}

The punctual locus \(P_{(s,t)}\) is disjoint from \(L_x\) if
\(s\ne x\). If \(s=x\), their intersection consists of the
divisor \(N[(x,t)]\) on \(\{x\}\times E\), which belongs to
\(L_x\) since \(Nt=0\).

Choose local additive coordinates \((z,w)\) centered at
\((x,t)\), with \(\{x\}\times E\) given by \(w=0\).
In the curvilinear chart about the ideal \((z^N,w)\),
the ideals have the form
\[
 \left(z^N+\sum_{i=0}^{N-1}a_i z^i,\quad
       w-\sum_{i=0}^{N-1}b_i z^i\right).
\]
In this chart, \(L_x\) is given by \(a_{N-1}=0\) and
\(b_i=0\) for all \(i\), whereas the reduced punctual locus
is given by \(a_i=0\) for all \(i\) and \(b_0=0\).
Both loci are smooth of dimension \(n\) at the intersection
point, and their tangent spaces have zero intersection.
Hence they intersect transversely in \(X_0\).
Interchanging the factors proves the second equality in
\eqref{eq:two-factor-pairing}.

Pairing with the classes \([L_x]\) and \([R_y]\) and reducing
modulo two gives a linear map on \(V_0\) whose restriction
to \(P\) sends \(\bar p_{(s,t)}\) to \((e_s,e_t)\).
By \eqref{eq:affine-nat-punctual}, this restriction is equivariant.
Its image lies in \(U\) and contains the linearly independent
vectors
\[
 (e_s,e_0)\quad(s\in B),\qquad
 (e_0,e_t)\quad(t\in B\setminus\{0\}).
\]
Since \(\dim_{\F_2}U=2N^2-1\), these vectors form a basis
of \(U\).
\end{proof}

\begin{prop}
\label{prop:translation-mod-two-faithfulness}
Let \(X=K_n(A)\), \(N=n+1\geq3\), and \(M=H^{2n}(X,\Z)/\Tors\).
The translation action of \(A[N]\) on \(M/2M\) is faithful.
\end{prop}

\begin{proof}
By \Cref{lem:joint-punctual-quotient}, the reduced punctual
classes on \(X_0\) are pairwise distinct. Since translation
by \((u,v)\) sends \(\bar p_{(0,0)}\) to \(\bar p_{(u,v)}\)
under the representation \eqref{eq:translation-representation},
the translation action on \(V_0\) is faithful.

To pass to an arbitrary abelian surface \(A\), choose a polarization
and join \(A\) to \(E\times E\), endowed with a product polarization
of the same type, in the family parametrized by the Siegel upper
half-space. The relative generalized Kummer manifolds form a smooth
proper family, on which the local system of \(N\)-torsion points
acts by translations. Parallel transport along a path joining the
two models identifies their middle cohomology lattices and
intertwines the translation actions. The same holds after reduction
modulo two, and the assertion follows.
\end{proof}


\subsection{The middle-cohomology obstruction}
\label{sec:integral}


We derive next the Smith--Thom non-maximality of generalized 
Kummer manifolds of dimension \(n\geq 2\) from the faithfulness 
of the translation action modulo two.

\begin{prop}
\label{thm:gK}
Let \(A\) be an abelian surface and \(X=K_n(A)\), with \(n\geq2\).
Every natural brane involution on \(X\) acts nontrivially on
\(M/2M\), where \(M=H^{2n}(X,\Z)/\Tors\).
\end{prop}

\begin{proof}
Write the inducing involution of \(A\) in the form
\(\varphi=t_b\circ s\), with \(b\in A[N]\), and let
\(\frakf\) be the induced involution on \(X\).
Suppose that \(\frakf_M^*\) acts trivially on \(M/2M\).
By \eqref{eq:cohomological-conjugation}, for every \(u\in A[N]\)
we have
\begin{equation}
\label{eq:general-commutator}
 \rho(s(u)-u)
 =
 \frakf_M^*\rho(u){\frakf_M^*}^{-1}\rho(u)^{-1}
 \equiv\id\pmod{2}.
\end{equation}
By \Cref{prop:translation-mod-two-faithfulness}, it follows
that \(s(u)=u\) for all \(u\in A[N]\).

If \(s\neq\id_A\), then by \Cref{lem:eigenspaces} we can choose
a vector \(x\in\Lambda^-\) which is primitive in \(\Lambda\).
The point \(u=x/N\bmod\Lambda\) has exact order \(N\) and satisfies
\(s(u)=-u\). Since \(N\geq3\), this contradicts the triviality
of \(s\) on \(A[N]\). Thus \(s=\id_A\). The remaining possibility is that 
\(\varphi=t_b\) with \(b\neq0\).
This too is excluded by \Cref{prop:translation-mod-two-faithfulness}.
\end{proof}

\begin{cor}
\label{cor:gK}
No natural brane involution on \(K_n(A)\), \(n\geq2\), is
Smith--Thom maximal.
\end{cor}

\begin{proof}
Suppose \(\frakf\) were Smith--Thom maximal. By \cite[Chapter~III, Proposition~4.16]{tomDieck}, 
\(\frakf\) would act trivially on \(H^*(X,\F_2).\) By the coefficient exact sequence, 
\(H^{2n}(X,\Z)/2H^{2n}(X,\Z)\) is an equivariant subspace of \(H^{2n}(X,\F_2)\), and its
natural quotient is \(M/2M.\) Hence \(\frakf_M^*\) would act trivially on \(M/2M\),
contradicting \Cref{thm:gK}.
\end{proof}


\section{From natural models to generalized Kummer-type manifolds}
\label{sec:deformation}


To extend the non-maximality result for natural real structures and 
holomorphic antisymplectic involutions to arbitrary manifolds of 
generalized Kummer type, we now next monodromy arguments.

\subsection{Parallel transport and monodromy}
\label{monodromy}

Following Markman \cite[Definition~1.1]{MarkmanSurvey}, a graded
ring isomorphism
\[
 P:H^*(X_1,\Z)\longrightarrow H^*(X_2,\Z)
\]
is called a \emph{parallel-transport operator} if it is induced
by parallel transport along a path in the integral cohomology
local system of a smooth proper holomorphic family of
hyper-K\"ahler manifolds having \(X_1\) and \(X_2\) as fibers.

The group of parallel-transport operators from \(X\) to itself
is called the \emph{monodromy group} of \(X\) and is denoted by
\[
 \Mon(X)\subset\Aut H^*(X,\Z).
\]
Its image on second cohomology is denoted by
\[
 \Mon^2(X)\subset O(H^2(X,\Z),q_X).
\]

\begin{lemma}
\label{lem:involutions-monodromy}
Let \(X\) be a hyper-K\"ahler manifold. If \(c\) is a holomorphic
automorphism of finite order or a real structure on \(X\), then
\(c^*\in\Mon(X)\).
\end{lemma}

\begin{proof}
Suppose first that \(c\) is holomorphic of order \(r\), and let
\(\zeta_r=\exp(2\pi i/r)\).
The quotient
\[
 \frac{X\times\C^*}{\langle(c,t\mapsto\zeta_r t)\rangle}
 \longrightarrow\C^*,
 \qquad [x,t]\longmapsto t^r,
\]
is a smooth proper isotrivial family whose monodromy around
the origin is \(c^*\), up to the choice of generator of
\(\pi_1(\C^*)\).

If \(c\) is a real structure, choose a compatible hyper-K\"ahler
structure \((g,I,J,K)\) as in \Cref{subsec:brane-involutions},
with \(\sigma=\omega_J+i\omega_K\) normalized so that
\(c^*\sigma=\overline{\sigma}\).
By hyper-K\"ahler rotation, \(c\) becomes a holomorphic
antisymplectic involution of \((X,J)\)
\cite[Proposition~4.1]{BFGK}.
The assertion then follows from the holomorphic case, since
the twistor family is differentiably trivial.
\end{proof}

For a hyper-K\"ahler manifold \(Z\), let
\begin{equation}
\label{eq:H2-trivial-automorphisms}
 G_Z=\ker\left(\Aut(Z)\longrightarrow O(H^2(Z,\Z),q_Z)\right),
\end{equation}
where \(\Aut(Z)\) denotes the group of holomorphic automorphisms
of \(Z\) and the action on cohomology is given by \(g\mapsto(g^{-1})^*\).

For a natural generalized Kummer model \(X=K_n(A)\),
with \(N=n+1\geq3\), by the description of Boissi\`ere,
Nieper-Wi{\ss}kirchen, and Sarti \cite[Corollary~5(2)]{BNS11},
we have
\begin{equation}
\label{eq:kummer-H2-trivial-group}
 G_X=A[N]\rtimes\langle\fraki\rangle
 \simeq(\Z/N\Z)^4\rtimes\Z/2\Z,
\end{equation}
where \(\fraki\) is induced by inversion on \(A\) and
\(\fraki\frakt_a\fraki^{-1}=\frakt_{-a}\).

By Hassett and Tschinkel \cite[Theorem~2.1]{HT}, the groups
\(G_Z\) form a local system of finite groups in deformation
families of manifolds of generalized Kummer type, acting
fiberwise on the family.

\begin{lemma}
\label{lem:equivariant-parallel-transport}
Let \(\pi:\mathcal X\longrightarrow B\) be a smooth proper
holomorphic family of manifolds of generalized Kummer type,
and let \(\gamma:[0,1]\to B\) be a piecewise smooth path
joining \(b_0\) and \(b_1\).
Parallel transport along \(\gamma\) can be realized by a
diffeomorphism
\[
 \Phi:\mathcal X_{b_0}\xrightarrow{\sim}\mathcal X_{b_1}
\]
which is equivariant with respect to the identification of
\(G_{\mathcal X_{b_0}}\) and \(G_{\mathcal X_{b_1}}\) given by
the Hassett--Tschinkel local system.

In particular, corresponding involutions have diffeomorphic
fixed loci and the same Smith--Thom deficiency.
\end{lemma}

\begin{proof}
Pull back the family along \(\gamma\), working on each smooth
subinterval. The local system identifies the groups on the
fibers with a fixed finite group acting on the pulled-back
family. Averaging a Riemannian metric over this group gives
an invariant Ehresmann connection whose parallel transport
is equivariant.
\end{proof}

We will also use the following description of the kernel
of the restriction of monodromy to second cohomology.

\begin{thm}
\label{thm:full-monodromy-kernel}
Let \(Y\) be a manifold of generalized Kummer \(n\)-type,
\(n\geq2\). Then
\[
 \ker\left(\Mon(Y)\longrightarrow\Mon^2(Y)\right)
 =
 \operatorname{im}\left(
 G_Y\longrightarrow\Aut H^*(Y,\Z)\right).
\]
\end{thm}

\begin{proof}
For a natural model \(X=K_n(A)\), this is stated explicitly
in \cite[proof of Theorem~1.4, p.~286]{Markman}.
By \Cref{lem:equivariant-parallel-transport}, parallel
transport from \(X\) to \(Y\) identifies their monodromy
groups and their degree-two kernels, as well as the
cohomological images of \(G_X\) and \(G_Y\).
\end{proof}


\subsection{The degree-two lattice of an involution}


Let \(Y\) be a manifold of generalized Kummer \(n\)-type,
with \(N=n+1\geq3\), and let \(L_Y=H^2(Y,\Z)\), equipped
with the BBF pairing.
By \eqref{eq:BBF-lattice-kummer}, there is a lattice isometry
\[
 L_Y\simeq L_N=U^{\oplus3}\oplus\Z\delta_0,
 \qquad \delta_0^2=-2N.
\]
Such an isometry is called a \emph{marking} of \(Y\).

For an even lattice \(L\), let \(A_L=L^\vee/L\) denote
its discriminant group, equipped with the induced quadratic
form with values in \(\Q/2\Z\).
In particular, \(A_{L_N}\simeq\Z/(2N)\Z\), generated by
\([\delta_0/(2N)]\).
For an isometry \(g\) acting as \(\pm\id\) on \(A_{L_N}\),
we define its \emph{discriminant character} by
\begin{equation}\label{eq:discriminant-character}
 g|_{A_{L_N}}=\chi(g)\id,
 \qquad \chi(g)\in\{\pm1\}.
\end{equation}

Let \(O^+(L_N)\) denote the subgroup of isometries preserving
the orientation of maximal positive subspaces.
By Mongardi's description of the degree-two monodromy group
\cite[Theorem~4.3]{Mongardi}, under any marking,
\begin{equation}\label{eq:Mongardi-monodromy-group}
 \Mon^2(Y)=
 \left\{g\in O^+(L_N):
 g|_{A_{L_N}}=\pm\id,\quad \det(g)\chi(g)=1\right\}.
\end{equation}
In particular, the discriminant character of a monodromy
operator is independent of the marking, and
\begin{equation}\label{eq:det-chi-relation}
 \det(g)=\chi(g),\qquad g\in\Mon^2(Y).
\end{equation}
The subgroup
\[
 \widetilde{SO}^{+}(L_N)
 =
 \left\{g\in O^+(L_N):
 \det(g)=1,\quad g|_{A_{L_N}}=\id\right\}
\]
is thus contained in \(\Mon^2(Y)\).

\begin{lemma}
\label{lem:mod2-monodromy-eigenspaces}
Let \(Y\) be of generalized Kummer \(n\)-type, \(n\geq2\), and let \(\tau\in\Mon^2(Y)\) 
be an involution satisfying \(\tau\equiv\id\pmod2\). If \(L^\pm=\ker(\tau\mp\id)\), then
\[
 L_Y=L^+\oplus L^-,
 \qquad L^+\perp L^-,
 \qquad A_{L_Y}\simeq A_{L^+}\oplus A_{L^-}.
\]
Moreover, if \(\chi(\tau)=+1\), then \(L^-\) is even unimodular, whereas if \(\chi(\tau)=-1\), 
then \(L^+\) is even unimodular.
\end{lemma}

\begin{proof}
Since \(\tau\equiv\id\pmod2\), the endomorphisms
\[
 \frac{\id+\tau}{2},\qquad \frac{\id-\tau}{2}
\]
are complementary integral projectors with images \(L^+\) and \(L^-\), respectively. 
This gives the orthogonal decomposition and the corresponding decomposition of 
discriminant groups.

If \(\chi(\tau)=+1\), then \(\tau\) acts as \(-\id\) on \(A_{L^-}\) and as \(\id\) on \(A_{L_Y}\). 
Therefore, \(A_{L^-}\) is annihilated by \(2\). The same holds for \(A_{L^+}\) if \(\chi(\tau)=-1\).
Since \(A_{L_Y}\) is cyclic, the corresponding discriminant group is either trivial or 
isomorphic to \(\Z/2\Z\). On the other hand, by \eqref{eq:det-chi-relation},
\[
 (-1)^{\rk L^-}=\det(\tau)=\chi(\tau).
\]
Since \(\rk L_Y=7\), we see that \(L^-\) has even rank when
\(\chi(\tau)=+1\), and \(L^+\) has even rank when
\(\chi(\tau)=-1\).

If the discriminant group of the corresponding eigensublattice
were isomorphic to \(\Z/2\Z\), its Gram matrix would have
corank one after reduction modulo two. However, the reduction
of the Gram matrix of an even lattice is alternating and
therefore has even rank. This contradicts the even rank of
the eigensublattice.
Hence the corresponding discriminant group is trivial.
\end{proof}

\begin{prop}
\label{prop:kummer-lattice-involution}
Let \(Y\) be of generalized Kummer \(n\)-type, \(n\geq2\),
and let \(\tau\in\Mon^2(Y)\) be an involution satisfying
\(\tau\equiv\id\pmod2\).
Fix a marking
\[
 L_Y\simeq L_N
 =U\oplus U^{\oplus2}\oplus\langle-2N\rangle,
 \qquad N=n+1,
\]
and, for \(\varepsilon\in\{\pm1\}\), let
\[
 r_\varepsilon
 =
 \id_U\oplus(-\id_{U^{\oplus2}})
 \oplus(\varepsilon\,\id_{\langle-2N\rangle}).
\]
Suppose that the eigensublattices \(L^\pm=\ker(\tau\mp\id)\)
have signatures
\[
 \operatorname{sign}(L^+)=(1,\rk L^+-1),
 \qquad
 \operatorname{sign}(L^-)=(2,\rk L^--2).
\]
Then \(\tau\) is conjugate to \(r_{\chi(\tau)}\) by an element
of \(\widetilde{SO}^{+}(L_N)\).
The corresponding eigensublattices are, up to isometry,
\[
\begin{array}{@{}c@{\qquad}c@{\qquad}c@{}}
\toprule
\chi(\tau) & L^+ & L^-\\
\midrule
+1 & U\oplus\langle-2N\rangle
   & U^{\oplus2}\\[4pt]
-1 & U
   & U^{\oplus2}\oplus\langle-2N\rangle\\
\bottomrule
\end{array}
\]
\end{prop}

\begin{proof}
Recall that the signature of an even unimodular lattice
is divisible by eight.

If \(\chi(\tau)=+1\), then \(L^-\) is even unimodular by
\Cref{lem:mod2-monodromy-eigenspaces}.
The signature congruence
\[
 4-\rk L^-\equiv0\pmod8
\]
gives \(\rk L^-=4\), and hence \(L^-\simeq U^{\oplus2}\).

Similarly, if \(\chi(\tau)=-1\), then \(L^+\) is even
unimodular, and the congruence
\[
 2-\rk L^+\equiv0\pmod8
\]
gives \(\rk L^+=2\), so \(L^+\simeq U\).

In either case, the other eigensummand has the same
discriminant form as \(L_N\). Since it is indefinite, has
cyclic discriminant group, and has rank at least three,
Nikulin's uniqueness theorem
\cite[Corollary~1.13.3]{Nikulin1980} determines its isometry
class. This gives the decompositions in the statement.

The above decompositions give an isometry of \(L_N\)
conjugating \(\tau\) to \(r_{\chi(\tau)}\).
By Nikulin's theorem \cite[Theorem~1.14.2]{Nikulin1980},
every isometry of the discriminant form of \(L_N\) can be
realized by an isometry of the non-unimodular eigensummand
of \(r_{\chi(\tau)}\).
Composing the conjugating isometry with a suitable such
isometry, extended by the identity on the other eigensummand,
we may arrange that it acts trivially on \(A_{L_N}\).

Finally, choose a hyperbolic plane in the unimodular
eigensummand of \(r_{\chi(\tau)}\).
Interchanging its two basis vectors reverses the determinant
but preserves the orientation of maximal positive subspaces,
while changing the signs of both basis vectors preserves
the determinant but reverses this orientation.
Both isometries, extended by the identity, commute with
\(r_{\chi(\tau)}\) and act trivially on \(A_{L_N}\).

Composing the conjugating isometry with these isometries
if necessary, we obtain an element of
\(\widetilde{SO}^{+}(L_N)\), as required.
\end{proof}

\begin{cor}
\label{cor:kummer-antisymplectic-degree-two}
Let \(Y\) be of generalized Kummer \(n\)-type, \(n\geq2\),
and let \(c\) be either a holomorphic antisymplectic
involution or a real structure.
If \(c^*=\id\) on \(L_Y/2L_Y\), then the action of \(c^*\)
on \(L_Y\) is monodromy conjugate to
\(r_{\chi(c^*|_{L_Y})}\).
\end{cor}

\begin{proof}
By \Cref{lem:involutions-monodromy}, the operator
\(\tau=c^*|_{L_Y}\) belongs to \(\Mon^2(Y)\).
If \(c\) is a real structure, the hyper-K\"ahler rotation
used in the proof of that lemma allows us to regard \(c\)
as a holomorphic antisymplectic involution without changing
its action on the lattice \(L_Y\).

Averaging a K\"ahler class under \(c\) gives a positive
direction in \(L^+_{\R}\), while the real and imaginary parts
of the holomorphic symplectic form span a positive plane
in \(L^-_{\R}\). Since \(L_Y\) has signature \((3,4)\),
the eigensublattices have signatures
\[
 \operatorname{sign}(L^+)=(1,\rk L^+-1),
 \qquad
 \operatorname{sign}(L^-)=(2,\rk L^--2).
\]
The assertion follows from
\Cref{prop:kummer-lattice-involution}.
\end{proof}


\subsubsection{Realization of conjugacy classes}
\label{rem:kummer-natural-degree-two-models}


Let \(A=E_1\times E_2\), where
\(E_j=\C/(\Z+it_j\Z)\), \(t_j>0\).
Consider the holomorphic antisymplectic involution
\[
 (z_1,z_2)\longmapsto(z_1,-z_2)
\]
and the real structure
\[
 (z_1,z_2)\longmapsto(\overline z_1,\overline z_2).
\]
In both cases, the positive and negative eigensublattices
of \(H^1(A,\Z)\) are complementary and have rank two.
Taking exterior squares gives an orthogonal decomposition
\[
 H^2(A,\Z)\simeq U\oplus U^{\oplus2},
\]
with eigenvalues \(+1\) and \(-1\), respectively.

Both induced involutions preserve the exceptional divisor
of the Hilbert--Chow morphism. The holomorphic involution
fixes its cohomology class, while the real structure sends
it to its negative, since it reverses the complex normal
orientation. Since the second integral cohomology is
torsion-free, their actions on \(\delta_0\) are given by
\(+1\) and \(-1\), respectively.

By \Cref{prop:kummer-lattice-involution}, their actions
on \(H^2(K_n(A),\Z)\) represent the monodromy conjugacy
classes of \(r_{+1}\) and \(r_{-1}\), respectively.


\subsection{From degree two to middle cohomology}
\label{subsec: deg2-deg2n}


For a manifold \(Y\) of generalized Kummer \(n\)-type, let
\[
 M_Y=H^{2n}(Y,\Z)/\Tors.
\]

\begin{prop}
\label{thm:kummer-type-nonmaximality}
Let \(Y\) be a manifold of generalized Kummer \(n\)-type,
with \(n\geq2\), and let \(c\) be either a real structure
or a holomorphic antisymplectic involution.
If \(c^*\) acts trivially on \(L_Y/2L_Y\), then its action
on integral cohomology is conjugate to that of a natural
real structure or holomorphic antisymplectic involution
on a suitable generalized Kummer manifold.

In particular, \(c^*\) cannot act trivially simultaneously
on \(L_Y/2L_Y\) and \(M_Y/2M_Y\).
\end{prop}

\begin{proof}
Let \(X=K_n(A)\) be the natural generalized Kummer model
of \Cref{rem:kummer-natural-degree-two-models}.
Choose the natural involution \(\beta\) on \(X\) whose
action on second cohomology has the same discriminant
character as \(c^*|_{L_Y}\).

By \Cref{lem:involutions-monodromy,cor:kummer-antisymplectic-degree-two},
parallel transport followed by conjugation by a monodromy operator on \(X\) 
identifies the cohomological action of\(c\) with an operator \(C\in\Mon(X)\) satisfying
\[
 C|_{H^2(X,\Z)}=\beta^*|_{H^2(X,\Z)}.
\]
Since \(\beta^*\) also belongs to \(\Mon(X)\) by \Cref{lem:involutions-monodromy}, 
the operator \((\beta^*)^{-1}C\) belongs to the kernel of the restriction of monodromy 
to second cohomology. By \Cref{thm:full-monodromy-kernel} and
\eqref{eq:kummer-H2-trivial-group}, we have
\begin{equation}
\label{eq:comparison-kernel-element}
 (\beta^*)^{-1}C=k^*, \qquad k=\frakt_a\circ\fraki^\epsilon,
\end{equation}
for some \(a\in A[N]\) and \(\epsilon\in\{0,1\}\). Thus \(C=(k\circ\beta)^*\).

Let \(s\) be the origin-preserving involution of \(A\) inducing \(\beta\). The composition 
\(k\circ\beta\) is induced by the affine map
\[
 f_A=t_a\circ\ell,
 \qquad \ell=(-1)^\epsilon s.
\]
Since \(\ell^2=\id\), we have
\[
 f_A^2=t_{a+\ell(a)}.
\]
On the other hand, \(C^2=\id\), since \(C\) is conjugate to \(c^*\). Hence the translation 
by \(a+\ell(a)\) acts trivially on cohomology. By  \Cref{thm:natural-kummer-middle-faithfulness}, 
\(a+\ell(a)=0\).

Thus \(f_A\) is an involution, of the same holomorphic antisymplectic or antiholomorphic 
type as \(s\), and \(C\) is the action of the natural involution \(\frakf=k\circ\beta\) on integral 
cohomology.

By \Cref{thm:gK}, \(\frakf^*\) acts nontrivially on \(M_X/2M_X\). The same therefore holds for 
\(c^*\) on \(M_Y/2M_Y\).
\end{proof}

\begin{proof}[Proof of \Cref{thm:main}]
Let \(c\) be a real structure or a holomorphic antisymplectic involution on a manifold \(Y\) 
of generalized Kummer \(n\)-type, with \(n\geq2\). If \(c\) were Smith--Thom maximal, 
it would act trivially on both \(L_Y/2L_Y\) and \(M_Y/2M_Y\), by the coefficient argument 
in the proof of \Cref{cor:gK}. This contradicts \Cref{thm:kummer-type-nonmaximality}.
\end{proof}


\section{Symplectic involutions}
\label{sec:symplectic}


In order to prove \Cref{thm:symplectic}, we first show that a
holomorphic symplectic involution acting trivially modulo two on
second cohomology must act trivially on integral second cohomology.
For this we need a numerical criterion for MBM classes.


\subsection{The degree-two action of a symplectic involution}


A rational \((1,1)\)-class of negative BBF square on a hyper-K\"ahler manifold \(Z\) is called 
\emph{monodromy birationally minimal} (MBM) if, after applying a suitable monodromy operator, 
its orthogonal hyperplane supports a wall of the K\"ahler cone of some birational model of \(Z\) 
\cite[Definition~1.13]{AmerikVerbitsky2015}. Closely related is the notion of a wall divisor 
introduced by Mongardi \cite[Definition~1.2]{Mongardi2015}. By \
cite[Theorem~1.19]{AmerikVerbitsky2015}, if \(D\) is an MBM class, then
\begin{equation}
\label{eq:wall-kahler}
 D^\perp\cap\mathcal K_Z=\emptyset,
\end{equation}
where \(\mathcal K_Z\) denotes the K\"ahler cone of \(Z\).

For a nonzero vector \(x\) in an integral lattice \(L\), we denote
by \(\operatorname{div}_L(x)\) the positive generator of the
ideal \((x,L)\subset\Z\).

\begin{lemma}\label{lem:kummer-max-div-wall}
Let \(Z\) be of generalized Kummer \(n\)-type, \(n\geq2\), and
let \(N=n+1\). Every primitive class \(D\in\Pic(Z)\) satisfying
\[
 D^2=-2N,
 \qquad
 \operatorname{div}_{L_Z}(D)=2N
\]
is an MBM class.
\end{lemma}

\begin{proof}
Choose a parallel-transport operator
\[
 P:H^2(Z,\Z)\longrightarrow H^2(K_n(A),\Z)\simeq L_N.
\]
Since \(D\) is primitive of divisibility \(2N\), the class \([P(D)/(2N)]\) generates the discriminant 
group \(A_{L_N}\). Thus we may write
\[
 \left[\frac{P(D)}{2N}\right]
 =
 \pm b\left[\frac{\delta_0}{2N}\right],
 \qquad 1\leq b\leq N.
\]
Comparing the squares in the discriminant quadratic form gives
\(b^2\equiv1\pmod{4N}\). Let now
\[
 a=\frac{b^2-1}{4N}\in\Z_{\geq0},
\]
and notice that 
\[
 \left(\frac{D}{2N}\right)^2
 =
 -\frac{1}{2N}
 =
 2a-\frac{b^2}{2N},
 \qquad
 0\leq2a<\frac{b^2}{2N}.
\]
By the numerical characterization of MBM classes in
\cite[Theorem~1.9]{Vikulova2025}, these conditions imply that
\(D\) is an MBM class.
\end{proof}

\begin{prop}
\label{prop:kummer-symplectic-degree-two}
Let \(Y\) be of generalized Kummer \(n\)-type, \(n\geq2\), and
\(c\) a holomorphic symplectic involution on \(Y\). Let \(N=n+1\).
If \(c^*=\id\) on \(L_Y/2L_Y\), then \(c^*=\id\) on \(L_Y\).
\end{prop}

\begin{proof}
Let \(\tau=c^*|_{L_Y}\). By \Cref{lem:involutions-monodromy},
\(\tau\in\Mon^2(Y)\), and by
\Cref{lem:mod2-monodromy-eigenspaces} we have an orthogonal
integral decomposition
\[
 L_Y=L^+\oplus L^-,
 \qquad L^\pm=\ker(\tau\mp\id).
\]

Let \(\sigma\) be a holomorphic symplectic form and \(\kappa\)
a \(c\)-invariant K\"ahler class, obtained by averaging.
Since \(\kappa,\operatorname{Re}\sigma,\operatorname{Im}\sigma\)
span a positive three-plane in \(L^+_{\R}\), and \(L_Y\) has
signature \((3,4)\), the lattice \(L^-\) is negative definite
and has rank at most four.

If \(\chi(\tau)=+1\), then
\Cref{lem:mod2-monodromy-eigenspaces} shows that \(L^-\) is even
unimodular. Since the signature of an even unimodular lattice
is divisible by eight, \(L^-=0\), and hence \(\tau=\id\).

If \(\chi(\tau)=-1\), then \(L^+\) is even unimodular.
Its signature is \(\rk L^--1\), so the same argument gives
\(\rk L^-=1\). Thus \(L^-=\Z D\) for a primitive class \(D\).
Since \(L^+\) is unimodular, the orthogonal decomposition gives
\[
 D^2=-2N,
 \qquad
 \operatorname{div}_{L_Y}(D)=2N.
\]
Moreover, \(D\) is orthogonal to both \(\sigma\) and
\(\overline{\sigma}\), and hence \(D\in\Pic(Y)\).
By \Cref{lem:kummer-max-div-wall}, \(D\) is an MBM class.
On the other hand, the invariant K\"ahler class \(\kappa\)
is orthogonal to \(D\), contradicting \eqref{eq:wall-kahler}.
Thus \(\chi(\tau)=-1\) is impossible.
\end{proof}


\subsection{Proof of \Cref{thm:symplectic}}


\begin{proof}
Let \(c\) be a nontrivial holomorphic symplectic involution on
a manifold \(Y\) of generalized Kummer \(n\)-type, \(n\geq2\).
Suppose that \(c^*\) acts trivially on both \(L_Y/2L_Y\) and
\(M_Y/2M_Y\).

By \Cref{prop:kummer-symplectic-degree-two}, \(c\in G_Y\).
Using \Cref{lem:equivariant-parallel-transport}, we transport
\(c\) to a nontrivial involution \(g\in G_X\) on a natural model
\(X=K_n(A)\), whose action on \(M_X/2M_X\) is also trivial.
By \eqref{eq:kummer-H2-trivial-group}, \(g\) is either an
inversion-type involution or a translation by a nonzero
two-torsion point. In either case, this contradicts
\Cref{thm:gK}.

Thus \(c^*\) cannot act trivially on both \(L_Y/2L_Y\) and
\(M_Y/2M_Y\), which excludes Smith--Thom maximality.
\end{proof}


\section{Effective lower bounds for Smith--Thom deficiency}
\label{sec:deficiency}


For an involution \(c\) on a compact manifold \(Y\), recall that the Smith--Thom deficiency is
\[
 \mathfrak D(c)=\mathfrak D(Y,c)
 =b_*(Y;\F_2)-b_*(Y^c;\F_2).
\]
Kalinin's spectral sequence \cite[Appendix~A]{DK} gives
\begin{equation}\label{eq:quant-smith-rank}
 \mathfrak D(c)\geq
 2\sum_q\rank_{\F_2}
 \bigl(c^*-\id\mid H^q(Y;\F_2)\bigr).
\end{equation}

For every \(q\geq0\), let \(F^q=H^q(Y,\Z)/\Tors\) and
\[
 \rho_q(c)=\rank_{\F_2}
 \bigl(c^*-\id\mid F^q/2F^q\bigr).
\]
The natural maps
\[
 H^q(Y,\F_2) \longleftarrow H^q(Y,\Z)/2H^q(Y,\Z) \longrightarrow F^q/2F^q
\]
are equivariant, the first being injective and the second surjective. Hence,
\begin{equation}\label{eq:middle-lattice-rank-comparison}
 \rho_q(c)\leq
 \rank_{\F_2}\bigl(c^*-\id\mid H^q(Y;\F_2)\bigr).
\end{equation}

From now on, \(Y\) is a manifold of generalized Kummer \(n\)-type, \(n\geq2\), equipped 
with a brane involution \(c\), and \(N=n+1\). By Poincar\'e duality, the ranks of \(c^*-\id\) 
on cohomologywith \(\F_2\)-coefficients in degrees two and \(4n-2\) coincide. Therefore, 
by  \eqref{eq:quant-smith-rank} and \eqref{eq:middle-lattice-rank-comparison},
\begin{equation}
\label{eq:master-deficiency}
 \mathfrak D(c)\geq4\rho_2(c)+2\rho_{2n}(c).
\end{equation}
We shall estimate the second term using the translation representation in middle cohomology.


\subsection{The translation group and its middle-cohomology representation}


For a manifold \(Y\) of generalized Kummer \(n\)-type, we define
\begin{equation}\label{eq:intrinsic-translations}
 \Gamma_Y=\langle g\in G_Y:\operatorname{ord}(g)>2\rangle.
\end{equation}

\begin{prop}\label{prop:transported-translation-regular}
Let \(Y\) be a manifold of generalized Kummer \(n\)-type, with \(N=n+1\geq3\). Then 
\(\Gamma_Y\) is a characteristic subgroup of \(G_Y\), isomorphic to \((\Z/N\Z)^4.\) Moreover, 
\(M_Y\otimes\Q\) contains a copy of the regular representation \(\Q[\Gamma_Y]\), and the 
action of \(\Gamma_Y\) on \(M_Y/2M_Y\) is faithful.
\end{prop}

\begin{proof}
Since every automorphism of \(G_Y\) preserves the orders of its elements, \(\Gamma_Y\) 
is characteristic.

For a natural model \(X=K_n(A)\), every element of \(G_X=A[N]\rtimes\langle\fraki\rangle\) 
outside the translation subgroup has order two, whereas \(A[N]\) is generated by elements of 
order \(N\geq3\). Hence \(\Gamma_X=A[N].\) The assertions about the translation representation 
on \(M_X\otimes\Q\) and \(M_X/2M_X\) follow from
\Cref{thm:natural-kummer-middle-faithfulness,prop:translation-mod-two-faithfulness}.
By \Cref{lem:equivariant-parallel-transport}, parallel transport identifies \(G_X\) with \(G_Y\), 
and hence \(\Gamma_X\) with \(\Gamma_Y\), and intertwines their actions on middle 
cohomology.
\end{proof}


\subsection{Two finite-action estimates}


We start by establishing a general estimate for regular representations of cyclic groups:

\begin{lemma}
\label{lem:quant-cyclic}
Let \(M\) be a free abelian group of finite rank and let \(T\in\Aut(M)\) have finite order \(m\).
Suppose that \(M\otimes\Q\) contains \(\ell\) copies of the regular representation of the cyclic 
group \(C_m=\langle T\rangle.\) Then
\[
 \rank_{\F_2}(T-\id\mid M/2M)\geq\ell\bigl(m-1-\nu_2(m)\bigr),
\]
where \(\nu_2(m)\) denotes the exponent of \(2\) in \(m\).
\end{lemma}

\begin{proof}
By assumption, \(M\otimes\Q\) contains a \(T\)-invariant subspace with a basis consisting of 
\(\ell\) groups of \(m\) vectors, with \(T\) cyclically permuting the vectors in each group. Let 
\(W\) be the image of \(T-\id\) on this subspace and \(P=M\cap W\). Then \(P\) is a primitive 
\(T\)-invariant sublattice of \(M\) of rank \(\ell(m-1)\).

Notice that  \(T\) is semisimple over \(\Q\) and the invariant subspace is one-dimensional. 
Also, on each regular summand, \(T\) acts by cyclic permutation of the basis vectors and hence has 
characteristic polynomial \(x^m-1\). Therefore, the characteristic polynomial on the nontrivial part is
\[
 \frac{x^m-1}{x-1}=1+x+\cdots+x^{m-1}.
\]
Evaluating at \(x=1\) and taking into account the \(\ell\) regular summands, we obtain
\begin{equation}\label{eq:quant-cyclic-det}
 \left|\det(T-\id_P)\right|=m^\ell.
\end{equation}

Let \(d_1,\ldots,d_{\ell(m-1)}\) be the Smith invariant factors of \(T-\id_P\) 
\cite{StanleySNF}. Since their product is \(m^\ell,\) we have
\[
 \sum_i\nu_2(d_i)=\ell\,\nu_2(m).
\]
Each even invariant factor contributes at least one to this sum, so at most \(\ell\,\nu_2(m)\) of 
the invariant factors are even. Since the rank modulo two equals the number of odd invariant 
factors, we obtain
\[
 \rank_{\F_2}(T-\id\mid P/2P) \geq\ell\bigl(m-1-\nu_2(m)\bigr).
\]
Finally, since \(P\) is primitive in \(M\), we have \(P\cap 2M=2P\). Thus \(P/2P\) embeds into 
\(M/2M\) as a \(T\)-invariant subspace, and the desired inequality follows.
\end{proof}

Let
\[
 \rho:\Gamma_Y\longrightarrow\Aut(M_Y), \qquad \rho(\gamma)=(\gamma^{-1})^*|_{M_Y},
\]
be the translation representation. For a brane involution \(c\), conjugation by \(c\) preserves 
\(G_Y\) and hence its characteristic subgroup \(\Gamma_Y.\) We denote by
\[
 \Phi_c:\Gamma_Y\longrightarrow\Gamma_Y, \qquad
 \Phi_c(\gamma)=c\gamma c^{-1},
\]
the resulting automorphism of \(\Gamma_Y\).

\begin{thm}
\label{thm:quant-general-finite-actions}
Let \(c\) be a brane involution on a manifold \(Y\) of generalized
Kummer \(n\)-type, \(n\geq2\).
Write \(N=n+1=2^a d\), with \(d\) odd, and denote by
\(\Gamma_Y[d]\) the subgroup of elements annihilated by \(d\).
Let \(m_c\) be the largest order of an element of
\(\im(\Phi_c-\id)\), and 
\[
 k_c=|\ker(\Phi_c-\id\mid\Gamma_Y[d])|.
\]
Then
\begin{equation}\label{eq:quant-general-finite-actions}
 \mathfrak D(c)\geq 4\rho_2(c)+ 
 \max\left\{2^{4a}(d^4-k_c),\, \frac{N^4}{m_c} \bigl(m_c-1-\nu_2(m_c)\bigr) \right\}.
\end{equation}
\end{thm}

\begin{proof}
In view of \eqref{eq:master-deficiency}, it suffices to estimate \(\rho_{2n}(c)\). If \(c^*\) acts 
trivially modulo two on middle cohomology, then so does every translation arising as a 
commutator with \(c\). More generally, lower bounds for the ranks of their cohomological
actions minus the identity give lower bounds for \(\rho_{2n}(c)\).
By \Cref{lem:quant-cyclic}, such bounds can be obtained
from the order of an individual translation. This, however, does not take into account the size 
of the subgroup of translations arising as commutators with \(c\). On the odd-order part of this 
subgroup, the representation is semisimple modulo two, allowing us to obtain a complementary 
estimate.

We denote by \(C\) both \(c^*|_{M_Y}\) and its reduction on \(M_Y/2M_Y\), and use \(\rho\) 
also for the induced representation on \(M_Y/2M_Y\).

\medskip

\noindent\emph{The cyclic estimate.}
For \(u\in\Gamma_Y\), let \(v=(\Phi_c-\id)u\) and let \(m\) be its order. In the regular 
representation of \(\Gamma_Y\), the basis vectors corresponding to each coset of 
\(\langle v\rangle\) span a copy of the regular representation of \(\langle v\rangle\).
Since there are \(N^4/m\) such cosets, applying
\Cref{lem:quant-cyclic} with \(\ell=N^4/m\) gives
\begin{equation}\label{eq:quant-translation-rank}
 \rank_{\F_2}(\rho(v)-\id\mid M_Y/2M_Y) \geq\frac{N^4}{m}\bigl(m-1-\nu_2(m)\bigr).
\end{equation}

Let \(T=\rho(u)\). Since
\[
 [C,T]-\id
 =
 \bigl((C-\id)T-T(C-\id)\bigr)C^{-1}T^{-1},
\]
we have
\begin{equation}\label{eq:rank-li-alg}
 \rank_{\F_2}([C,T]-\id\mid M_Y/2M_Y) \leq2\rho_{2n}(c).
\end{equation}
On the other hand, the relation \(C\rho(u)C^{-1}=\rho(\Phi_c(u))\) gives
\[
 [C,\rho(u)]=\rho\bigl((\Phi_c-\id)u\bigr).
\]
From  \eqref{eq:quant-translation-rank} and \eqref{eq:rank-li-alg}, we obtain
\begin{equation}\label{eq:rho-even-part}
 2\rho_{2n}(c)\geq \frac{N^4}{m}\bigl(m-1-\nu_2(m)\bigr).
\end{equation}

\medskip

\noindent\emph{The odd-part estimate.}
Let \(\phi\) denote the restriction of \(\Phi_c\) to \(\Gamma_Y[d]\), and 
\[
 K=\im(\phi-\id).
\]
Since \(\phi^2=\id\), we have \(\phi|_K=-\id_K\). Consider the endomorphism
\[
 S_K=\sum_{k\in K}\rho(k)
\]
of \(M_Y\), and let \(L=\ker S_K\).
Then \(L\) is saturated in \(M_Y\) and invariant under \(C\), since conjugation by \(C\) permutes 
the summands of \(S_K\). Therefore,  \(L/2L\) is a \(C\)-invariant subspace of \(M_Y/2M_Y.\)

The regular representation of \(\Gamma_Y\) restricts to \(N^4/|K|\) copies of the regular 
representation of \(K.\) On each copy, \(S_K\) has rank one, and so
\begin{equation}
\label{eq:L-estimate}
 \rk L\geq N^4(1-|K|^{-1}).
\end{equation}

Since \(K\) has odd order, its representation on \((L/2L)\otimes_{\F_2}\overline{\F}_2\) 
decomposes into character spaces. The trivial character does not occur, since \(S_K\) acts on 
invariant vectors as multiplication by \(|K|\), which is the identity modulo two.

The relation
\[
 C\rho(k)C^{-1}=\rho(-k)
\]
shows that \(C\) interchanges the character spaces corresponding to \(\chi\) and \(\chi^{-1}.\)
Since \(|K|\) is odd and the trivial character does not occur, these spaces occur in distinct pairs. 
The rank of \(C-\id\) on each pair is half its dimension. From \eqref{eq:L-estimate}, we see now that 
\[
 \rho_{2n}(c)\geq\frac12\rk L \geq\frac{N^4}{2}(1-|K|^{-1}).
\]
Since \(|K|=d^4/|\ker(\phi-\id)|\), this gives
\begin{equation}
\label{eq:quant-odd-part}
 \rho_{2n}(c)\geq 2^{4a-1}\bigl(d^4-|\ker(\phi-\id)|\bigr).
\end{equation}

The theorem follows from \eqref{eq:master-deficiency}, \eqref{eq:quant-odd-part}, and 
\eqref{eq:rho-even-part} with \(m=m_c\).
\end{proof}


\subsection{Natural involutions with nontrivial linear part}


We now consider natural real structures, holomorphic antisymplectic involutions, and 
inversion-type involutions on \(X=K_n(A)\). If \(t_b\circ s\) is the inducing involution on \(A\), 
then \(\Phi_c=s|_{A[N]}\) by \eqref{eq:affine-nat-conjugation}. The case of two-torsion 
translations, for which \(s=\id_A\), will be treated separately.

\begin{prop}
\label{prop:quant-geometric-bounds}
Let \(N=n+1\geq3\), \(N\neq4\), and write \(N=2^a d,\) with \(d\) odd.
\begin{enumerate}
 \item If \(c\) is a natural real structure or a natural holomorphic antisymplectic involution on 
 \(K_n(A)\), then
 \[
 \mathfrak D(c)\geq
 \begin{cases}
 N^4-N^2, & N\text{ odd},\\
 \max\{N^4(1-d^{-2}),\,N^3(N-2a)\}, & N\text{ even}.
 \end{cases}
 \]

 \item If \(c\) is an inversion-type involution on \(K_n(A)\),  or, more generally, an involution 
 in \(G_Y\setminus\Gamma_Y\) on a manifold \(Y\) of generalized Kummer \(n\)-type, then
 \[
 \mathfrak D(c)\geq
 \begin{cases}
 N^4-1, & N\text{ odd},\\
 \max\{N^4(1-d^{-4}),\,N^3(N-2a)\}, & N\text{ even}.
 \end{cases}
 \]
\end{enumerate}
\end{prop}

\begin{proof}
We first consider a natural involution \(c\) induced by \(t_b\circ s\), with \(s\neq\id_A\). Write 
\(N=2^a d\), with \(d\) odd, and let \(\Lambda=H_1(A,\Z)\).

For even \(N\), the cyclic estimate gives a common lower bound for all these involutions. 
Indeed, by \Cref{lem:eigenspaces}, we can choose a vector \(x\in\Lambda^-\) which is primitive
in \(\Lambda\). The point
\[
 u=\frac{x}{N}\bmod\Lambda
\]
has order \(N\) and satisfies \(s(u)=-u,\) and so \((\Phi_c-\id)u=-2u\) has order \(N/2\).
Applying \eqref{eq:rho-even-part} with \(m=N/2\) and \(\nu_2(m)=a-1\), we obtain
\begin{equation}\label{eq:quant-natural-cyclic}
 2\rho_{2n}(c)\geq N^3(N-2a).
\end{equation}

For the odd-part estimate, we distinguish two cases. If \(c\) is a real structure or a holomorphic 
antisymplectic involution, then, by \Cref{lem:eigenspaces}, the eigensublattices \(\Lambda^\pm\) 
are saturated in \(\Lambda\) and have rank two. Since \(2\Lambda\subseteq\Lambda^++
\Lambda^-\) and \(d\) is odd, their reductions give a direct-sum decomposition
\[
 A[d]\simeq\Lambda/d\Lambda
 \simeq(\Lambda^+/d\Lambda^+)\oplus(\Lambda^-/d\Lambda^-).
\]
The action of \(s\) is the identity on the first summand and minus the identity on the second. 
Since \(d\) is odd, the fixed subgroup is precisely the first summand and has order \(d^2\).
 By \eqref{eq:quant-odd-part},
\begin{equation}
\label{eq:quant-natural-anti}
 2\rho_{2n}(c)\geq N^4(1-d^{-2}).
\end{equation}
For an inversion-type involution, \(s=-\id_A\), so its fixed subgroup on \(A[d]\) is trivial and we 
obtain
\begin{equation}
\label{eq:quant-inversion}
 2\rho_{2n}(c)\geq N^4(1-d^{-4}).
\end{equation}

For odd \(N\), we have \(d=N\), and the last two inequalities
give the required bounds by \eqref{eq:master-deficiency}.
For even \(N\), we combine the respective odd-part estimates
with \eqref{eq:quant-natural-cyclic}, again using \eqref{eq:master-deficiency}.

Finally, by \Cref{lem:equivariant-parallel-transport}, an involution in \(G_Y\setminus\Gamma_Y\) 
is transported to an inversion-type involution on a natural model. Since parallel transport
preserves \(\rho_{2n}(c)\), the bounds obtained in the inversion-type case also hold on \(Y\).
\end{proof}


\subsection{Rank estimates for two-torsion translations}
\label{subsec:translation-mod-two}


For two-torsion translations, the conjugation action on the translation subgroup is trivial and the 
above estimates do not give a positive lower bound. We study their action on middle cohomology 
directly, using the quotient of the span of the reduced punctual classes constructed in 
\Cref{lem:joint-punctual-quotient}.

\begin{prop}
\label{prop:translation-middle-rank}
Let \(Y\) be of generalized Kummer \(n\)-type, with
\(N=n+1\geq3\). If \(N\) is even and \(c\in\Gamma_Y\)
has order two, then
\begin{equation}
\label{eq:translation-middle-bound}
 \rho_{2n}(c)\geq2(N^2-1),
 \qquad
 \mathfrak D(Y,c)\geq4(N^2-1).
\end{equation}
In particular, these bounds hold for \(c=\frakt_h\) on
\(K_n(A)\) whenever \(0\ne h\in A[2]\) and \(N\) is even.
\end{prop}

\begin{proof} From \eqref{eq:master-deficiency}, we see that it suffices to show that 
\( \rho_{2n}(c)\geq2(N^2-1).\) By equivariant parallel transport, we may assume that \(c\)
is induced by translation by a point \(h=(h_1,h_2)\) of order two on the product model 
\(X_0=K_n(E\times E)\). Interchanging the factors and using the automorphism
\((x,y)\mapsto(x,x+y)\) of \(E\times E\), if necessary, we may assume that both \(h_1\) and 
\(h_2\) are nonzero.

Recall the notation of \Cref{subsec:translation-mod-two-faithfulness}:
\(B=E[N]\), \(V_0=M_{X_0}/2M_{X_0}\), and \(P\subset V_0\)
is the span of the reduced punctual classes.
By \Cref{lem:joint-punctual-quotient}, intersecting these classes with
the two families of Lagrangian projective spaces gives a \(B\times B\)-equivariant surjection
\[
 P\twoheadrightarrow U=\{(a,b)\in\F_2^B\oplus\F_2^B: \varepsilon(a)=\varepsilon(b)\},
\]
where \(\varepsilon\) denotes the sum of the coordinates.

Let \(C=\frakt_h^*|_{V_0}\), and denote its induced action on \(U\) by the same letter. On each 
copy of \(\F_2^B\), the action permutes the basis in \(N^2/2\) disjoint pairs. The invariant vectors 
are constant on each pair and hence have coordinate sum zero. Thus the invariant subspace 
of \(\F_2^B\oplus\F_2^B\) has dimension \(N^2\) and is contained in \(U\). Since \(\dim_{\F_2}
U=2N^2-1\), we obtain
\[
 \rank_{\F_2}(C-\id\mid P)
 \geq\rank_{\F_2}(C-\id\mid U)=N^2-1.
\]

By \eqref{eq:affine-nat-punctual}, \(P\) is totally isotropic for even \(N\). By Poincar\'e duality, 
the pairing on \(V_0\) is perfect, so the map
\[
 V_0\longrightarrow P^\vee,\qquad
 x\longmapsto\langle x,-\rangle|_P
\]
is surjective with kernel \(P^\perp.\) Since \(C\) is an involutive isometry, the action of \(C-\id\)
on \(V_0/P^\perp\simeq P^\vee\) is dual to its action on \(P,\) and hence has the same rank.

On the other hand, since \(P\subset P^\perp\), the kernel of the projection of \((C-\id)V_0\) 
onto \(V_0/P^\perp\) contains \((C-\id)P\). Thus both the image and the kernel of this projection 
have dimension at least \(\rank_{\F_2}(C-\id\mid P)\). Therefore, we have 
\[
 \rho_{2n}(c) \geq 2\rank_{\F_2}(C-\id\mid P) \geq 2(N^2-1).
\]
\end{proof}


\subsection{The sixfold case}
\label{subsec:quant-sixfold}


For \(N=4\), both middle-cohomology estimates used in the proof
of \Cref{prop:quant-geometric-bounds} vanish. However, the commutator used in the cyclic estimate is a nonzero two-torsion translation, 
so we can apply \Cref{prop:translation-middle-rank} instead.

\begin{cor}
\label{cor:quant-sixfold}
Let \(X=K_3(A)\) and let \(c\) be a natural real structure, a natural holomorphic antisymplectic 
involution, or an inversion-type involution. Then
\[
 \rho_6(c)\geq15,\qquad \mathfrak D(c)\geq30.
\]
The same bounds hold for every involution in \(G_Y\setminus\Gamma_Y\) on a manifold \(Y\) 
of generalized Kummer \(3\)-type.
\end{cor}

\begin{proof}
Let \(s\) be the linear part of the inducing involution on \(A\). As in the proof of 
\Cref{prop:quant-geometric-bounds}, we can choose \(u\in A[4]\) of order four such 
that \(s(u)=-u\). By \eqref{eq:affine-nat-conjugation},
\[
 [c,\frakt_u]=c\frakt_uc^{-1}\frakt_{-u} =\frakt_{s(u)-u}=\frakt_{2u}.
\]
Since \(u\) has order four, \(2u\) is a nonzero two-torsion point. By 
\Cref{prop:translation-middle-rank} and \eqref{eq:rank-li-alg},
\[
 30\leq\rho_6(\frakt_{2u})\leq2\rho_6(c).
\]
The deficiency estimate follows from \eqref{eq:master-deficiency}. The last assertion follows by 
equivariant parallel transport to a natural model, as in \Cref{prop:quant-geometric-bounds}.
\end{proof}

\begin{proof}[Proof of \Cref{thm:intro-deficiency}]
The bounds for natural involutions with nontrivial linear part are given by 
\Cref{prop:quant-geometric-bounds,cor:quant-sixfold}, and those for nonzero two-torsion 
translations by \Cref{prop:translation-middle-rank}.
\end{proof}


\end{document}